\documentclass[11pt,reqno]{amsart}
\usepackage[T1]{fontenc}
\usepackage[utf8]{inputenc}
\usepackage{lmodern}
\usepackage[margin=1in]{geometry}
\usepackage{amsmath,amssymb,amsthm,mathtools}
\usepackage{booktabs,array,longtable,listings,xcolor,microtype}
\usepackage[hidelinks]{hyperref}
\hypersetup{pdftitle={A counterexample to the Fomin-Kirillov nonnegativity conjecture},pdfauthor={Seung Jin Lee}}
\newtheorem{theorem}{Theorem}[section]
\newtheorem{proposition}[theorem]{Proposition}
\newtheorem{lemma}[theorem]{Lemma}
\newtheorem{corollary}[theorem]{Corollary}
\theoremstyle{definition}
\newtheorem{definition}[theorem]{Definition}
\theoremstyle{remark}

\newcommand{\E}{\mathcal E}
\newcommand{\A}{\mathcal A}
\newcommand{\I}{\mathcal I}
\newcommand{\CC}{\mathcal C}
\newcommand{\PP}{\mathcal P}
\newcommand{\SSS}{\mathcal S}
\newcommand{\R}{\mathbb R}

\newcommand{\LL}{\widetilde L}
\newcommand{\Orb}{\operatorname{Orb}}
\newcommand{\can}{\operatorname{can}}

\newcommand{\Schub}{\mathfrak S}
\newcommand{\WW}{W_*}
\newcommand{\filename}[1]{\texttt{\detokenize{#1}}}
\numberwithin{equation}{section}
\title[A counterexample to FK nonnegativity]{A counterexample to the Fomin--Kirillov\newline nonnegativity conjecture}
\author{Seung Jin Lee}
\date{November 1, 2026}

\begin{document}
\begin{abstract}
We give a computer-assisted counterexample to the nonnegativity conjecture
of Fomin and Kirillov. In the ordinary Fomin--Kirillov algebra $\E_8$,
the element $s_{(4,4)}(\theta_1,\theta_2,\theta_3)$ has no expression as
a nonnegative real linear combination of words in the positive generators.
We prove this by constructing a linear functional that is nonnegative on
every such word and takes the value $-1$ on this Schur element.
The functional is specified by 137 terminal commutation classes and a
terminating recursion. Exact integer computation reconstructs its
17,149 nonzero commutation classes and verifies all defining relations
through their 716,860 representatives. We prove why these finite checks
annihilate the entire defining ideal and include the complete input and
a reconstruction program. We also identify a nonzero homogeneous component
in the kernel of the Bruhat representation and determine, for the fixed
shape $(4,4)$, precisely which initial sets of Dunkl elements give
nonnegative evaluations.
\end{abstract}
\maketitle

\section{Introduction and main results}\label{sec:intro}

Fomin and Kirillov introduced a quadratic algebra whose commuting Dunkl
elements model the cohomology ring of the complete flag variety
\cite{FK}. Their nonnegativity conjecture asserts that every Schubert
polynomial evaluated at the Dunkl elements admits an expression with
nonnegative coefficients in the positive generators
\cite[Conjecture~8.1]{FK}; see also \cite[Conjecture~1]{MPP}.
Such expressions would give combinatorial formulas for Schubert structure
constants through the Bruhat representation. Positive formulas are known
in the Pieri cases and for several further shapes, including hooks,
hooks with a box added at $(2,2)$, and the $2\times2$ rectangle
\cite{P,MPP}.

We construct a separating functional for the shape $(4,4)$ in three
Dunkl variables in $\E_8$. Throughout, ``nonnegative'' refers to words
in generators $[ij]$ with $i<j$. The functional is linear, not
multiplicative. Its existence rules out even nonnegative \emph{real}
coefficients, and hence also nonnegative integer coefficients.

Here is the precise convention. Let
\[
 \A_n=\R\langle[ij]:1\le i<j\le n\rangle
\]
be the free associative algebra, and let $\I_n$ be the two-sided ideal
generated by
\begin{align}
 [ij]^2&=0,\label{eq:square}\\
 [ij][kl]&=[kl][ij]
       &&\text{if }\{i,j\}\cap\{k,l\}=\varnothing,\label{eq:commute}\\
 [ij][jk]&=[jk][ik]+[ik][ij]
       &&(i<j<k),\label{eq:triangle1}\\
 [jk][ij]&=[ij][ik]+[ik][jk]
       &&(i<j<k).\label{eq:triangle2}
\end{align}
The ordinary Fomin--Kirillov algebra is $\E_n=\A_n/\I_n$.
These are the standard relations; compare \cite[Section~2.1]{MPP}.
The convention $[ji]=-[ij]$ extends the notation to ordered pairs of
distinct indices, but the generators used to define positivity always
have their smaller index first.

Write $\E_n^+$ for the cone of elements that can be written as finite sums
\[
 \sum_w c_w w,\qquad c_w\in\R_{\ge0},
 \qquad w=[i_1j_1]\cdots[i_dj_d],\quad i_r<j_r.
\]
The Dunkl elements are
\begin{equation}\label{eq:dunkl}
 \theta_i^{(n)}=\sum_{j>i}[ij]-\sum_{j<i}[ji].
\end{equation}
They commute pairwise. In $\E_8$ we omit the superscript and set
\begin{equation}\label{eq:target}
 H_r=h_r(\theta_1,\theta_2,\theta_3),\qquad
 F=s_{(4,4)}(\theta_1,\theta_2,\theta_3)=H_4^2-H_5H_3.
\end{equation}
The last equality is the Jacobi--Trudi identity.

\begin{theorem}\label{thm:main}
There is a linear functional $L:\E_8\to\R$ such that:
\begin{enumerate}
\item $L(w)\ge0$ for every word in the positive generators;
\item $L$ vanishes outside degree $8$, and in degree $8$ it is nonzero
on exactly $17,149$ commutation classes, where its values are $1$, $2$,
or $3$;
\item $L(H_4^2)=0$ and $L(H_5H_3)=1$.
\end{enumerate}
In particular, $L(F)=-1$ and $F\notin\E_8^+$.
\end{theorem}

The permutation $u=16723458\in S_8$ is Grassmannian with descent at $3$
and associated partition $(7-3,6-2,1-1)=(4,4,0)$. Consequently
\[
 \Schub_u(x_1,\ldots,x_8)=s_{(4,4)}(x_1,x_2,x_3),
\]
so Theorem~\ref{thm:main} gives a counterexample to the conjecture in
its standard ordinary form.

The proof consists of algebraic arguments and an explicit finite
computation. Appendix~\ref{app:seeds} lists the entire input of 137
terminal values. Appendix~\ref{app:code} gives a Python program using
only the standard library that reconstructs the functional, verifies
the relations, and evaluates $F$. No numerical optimization output is
used in this verification. A second reconstruction and additional
audits are supplied as ancillary files.

\begin{corollary}\label{cor:range}
For $1\le k\le n$,
\[
 s_{(4,4)}(\theta_1^{(n)},\ldots,\theta_k^{(n)})\in\E_n^+
 \quad\Longleftrightarrow\quad k\le2\ \text{or}\ n-k\le4.
\]
Thus $n=8$ is the smallest ambient size at which a counterexample
for this fixed shape and an initial set of Dunkl variables occurs.
\end{corollary}

Section~\ref{sec:range} proves this corollary. No assertion is made
that $(4,4)$ is the smallest counterexample among all partitions,
or that degree $8$ is the smallest possible degree.

\section{Commutation classes and terminating positive expansions}\label{sec:height}

Let $\CC$ be the set of length-$8$ words modulo the adjacent
interchanges in \eqref{eq:commute}. We call its elements
\emph{commutation classes} and write $\langle w\rangle$ for the class
of $w$. For $C\in\CC$, let $\Orb(C)$ denote all its representative
words. Order the positive generators lexicographically by $(i,j)$,
and use the induced lexicographic order on words. Then
\[
 \can(C)=\min\Orb(C)
\]
is the canonical representative. These classes are taken before
imposing squares and triangle relations; they are not asserted to
form a basis of $\E_8$.

Define the height by
\[
 \eta([i_1j_1]\cdots[i_8j_8])=\sum_{r=1}^8(j_r-i_r).
\]
It is constant on each commutation class. A \emph{positive expansion}
is an application of \eqref{eq:triangle1} or \eqref{eq:triangle2}
from left to right, in any word context. We write
$C\longrightarrow C_1+C_2$ for the resulting classes, allowing
multiplicity if the two children coincide.

\begin{lemma}\label{lem:height}
Every child of a positive expansion has strictly larger height than
its parent. Every path of successive positive expansions has length
at most $48$.
\end{lemma}
\begin{proof}
In \eqref{eq:triangle1}, the parent pair has height $k-i$.
The child pairs have heights $(k-i)+(k-j)$ and $(k-i)+(j-i)$,
respectively. The same computation applies to
\eqref{eq:triangle2}. Context factors contribute equally to both
sides. Finally $8\le\eta\le56$ for words of length $8$ in $\A_8$.
\end{proof}

\begin{definition}
A commutation class is \emph{terminal} if no positive expansion is
available in any of its representative words.
\end{definition}

Terminality must be checked on every representative, not just the
canonical representative: commuting disjoint factors can expose
another pair. We do not include square reduction in this definition.
Squares are checked separately when descending to the quotient.

\section{Defining the functional from terminal data}\label{sec:recursion}

Let $\SSS\subset\CC$ be the 137 classes in
Appendix~\ref{app:seeds}, with prescribed values
$c:\SSS\to\{1,2\}$. There are 124 entries of value $1$ and 13
of value $2$. Every terminal class not listed there receives value $0$.

To make the recursion unambiguous, fix the following choice of
expansion on a nonterminal class. Inspect its representatives in
lexicographic order, and inspect the adjacent positions in each
representative from left to right. Select the first applicable
positive expansion, with children $C_1,C_2$.

\begin{definition}\label{def:lambda}
For $C\in\CC$, define
\begin{equation}\label{eq:recursion}
 \lambda(C)=
 \begin{cases}
 c(C),&C\in\SSS,\\
 0,&C\text{ terminal and }C\notin\SSS,\\
 \lambda(C_1)+\lambda(C_2),&C\text{ nonterminal}.
 \end{cases}
\end{equation}
Define a linear functional $\LL:\A_8\to\R$ on words by
\[
 \LL(w)=
 \begin{cases}
 \lambda(\langle w\rangle),& |w|=8,\\
 0,& |w|\ne8.
 \end{cases}
\]
\end{definition}

Lemma~\ref{lem:height} makes the recursion well-defined, and all its
values are nonnegative integers. These observations do not yet imply
that $\LL$ descends to $\E_8$: consistency with unchosen expansions
and with square relations still has to be verified. In particular,
termination alone is not a claim of confluence.

\subsection{The finite set of candidate nonzero classes}
In a positive expansion $C\longrightarrow C_1+C_2$, call $C$ a
\emph{parent} of each child. Let $\PP$ be the closure of $\SSS$
under taking all such parents, using every representative and every
adjacent position. Equivalently, one replaces either right-hand pair
in a triangle relation by its left-hand pair, and closes under
disjoint commutations. Reverse expansions strictly decrease height,
and every commutation class has finitely many representatives, so
this construction terminates.

\begin{lemma}\label{lem:support}
If $\lambda(C)>0$, then $C\in\PP$. In particular,
$\lambda(C)=0$ for $C\notin\PP$.
\end{lemma}
\begin{proof}
If $C$ is nonterminal and has positive value, at least one child of
its selected expansion has positive value. Repeating this choice
must terminate, by increasing height, at a class of positive
terminal value. That terminal class belongs to $\SSS$. Reversing
the resulting path shows that $C$ belongs to $\PP$.
\end{proof}

Before verification, $\PP$ is only a candidate support: a class may
have some expansion path to $\SSS$ without its \emph{selected}
expansion producing a positive value. The computation evaluates all
classes of $\PP$ in decreasing height and checks that their values
are positive and compatible with every available expansion.

\section{Why the finite checks suffice}\label{sec:ideal}

\begin{lemma}[Finite support verification]\label{lem:finite}
Let $\varphi:\A_n\to\R$ be linear, zero outside degree $d$,
constant on commutation classes, and supported on a set $P$ of
length-$d$ commutation classes. Suppose that:
\begin{enumerate}
\item no representative of a class in $P$ contains an adjacent square;
\item whenever any of the three terms of a triangle relation occurs
as an adjacent pair in a representative of a class in $P$, the value
of the entire relation in that word context is zero.
\end{enumerate}
Then $\varphi(\I_n)=0$.
\end{lemma}
\begin{proof}
Because the defining relations are homogeneous of degree $2$, the
degree-$d$ part of $\I_n$ is spanned by
\[
 u r v,\qquad |u|+|v|=d-2,
\]
where $r$ is a defining relation and $u,v$ are words. Disjoint
commutations vanish because $\varphi$ is constant on commutation
classes. If a square context had nonzero value, its class would
lie in $P$, contradicting the first condition.

For a triangle context, if all three terms have classes outside
$P$, all three values are zero. Otherwise a term is a representative
of a class in $P$, and the second condition applies to that
representative and that adjacent position. Thus every spanning
element has value zero. All other homogeneous degrees vanish by
assumption, which proves the assertion.
\end{proof}

This argument uses the full defining ideal, not a truncation of a
list of consequences. Once the hypotheses are verified, every
derived higher-degree relation is automatically annihilated; a
Gr\"obner basis is unnecessary.

\subsection{Reverse closure followed by forward checks}
For the set $\PP$, reverse closure ensures that if either child of
a triangle context belongs to $\PP$, its parent also belongs to
$\PP$. It therefore suffices to check
\begin{equation}\label{eq:allforward}
 \lambda(C)=\lambda(C_1)+\lambda(C_2)
\end{equation}
for \emph{every} forward expansion of \emph{every} representative
of every class in $\PP$. Values outside $\PP$ are zero by
Lemma~\ref{lem:support}. A triangle context whose parent is outside
$\PP$ then has both children outside $\PP$ as well.

The program in Appendix~\ref{app:code} may initially choose a
different available expansion from Definition~\ref{def:lambda}.
This does not create an ambiguity: after it verifies
\eqref{eq:allforward} for every expansion, its values satisfy the
fixed recursion, with the same terminal values and zero values
outside $\PP$. Descending induction on height gives equality
with $\lambda$.

If reverse closure reaches a word with an adjacent square, the
verification must fail. Removing such a word from the candidate
support and proceeding would invalidate the argument. The
reconstruction program instead raises an error immediately.

\section{The exact integer certificate}\label{sec:certificate}

\begin{proposition}[Finite computation]\label{prop:certificate}
Starting with the entries of Appendix~\ref{app:seeds}, reverse
closure and decreasing-height evaluation give the values in
Table~\ref{tab:counts}. Every seed class is terminal, all candidate
classes have positive value, every alternative forward expansion
has the same value, and no candidate representative contains an
adjacent square.
\end{proposition}

\begin{table}[htbp]
\centering
\caption{Reconstruction from the 137 terminal values. Context counts
count occurrences; they are not numbers of distinct relations.}\label{tab:counts}
\begin{tabular}{lr}
\toprule
Quantity & Value\\
\midrule
Terminal seed classes & $137=124+13$\\
Nonzero commutation classes & $17,149$\\
Classes of value $1$ & $13,566$\\
Classes of value $2$ & $2,984$\\
Classes of value $3$ & $599$\\
All representative words & $716,860$\\
Forward left-hand contexts checked & $990,283$\\
Right-hand contexts processed in reverse closure & $1,060,597$\\
Total triangle contexts & $2,050,880$\\
Square or triangle violations & $0$\\
\bottomrule
\end{tabular}
\end{table}

\begin{proof}[Verification of Proposition~\ref{prop:certificate}]
The complete reconstruction program is printed in
Appendix~\ref{app:code}. It stores words as integers, using six bits
per generator, and first takes the closure under disjoint swaps
and reverse triangle moves. It partitions that set into
commutation classes by explicit breadth-first or depth-first
traversal of disjoint swaps. It checks that the terminal classes
are exactly the prescribed seed classes, assigns values in
decreasing height, and checks every forward triangle context.
All values and equality checks use Python integers. The program
terminates successfully and returns Table~\ref{tab:counts}.

A separate program, \filename{reconstruct_canonical.py}, constructs
the same weighted classes using lexicographic canonical
representatives. The resulting classes and weights agree exactly
with those reconstructed by the raw-word program.

The ancillary program \filename{verify_full_certificate.py}
provides a further check that does not use reverse closure or the
height recursion. It expands the complete weighted-class list into
all representative words and tests every defining relation
touching its support. Triangle relations are generated from the
signed cyclic identity
\[
 [ij][jk]+[jk][ki]+[ki][ij]=0
 \qquad(i,j,k\text{ distinct}),
\]
using $[ji]=-[ij]$. This gives $112$ distinct triangle relations
and $2,050,880$ contextual checks. It also verifies
$2,967,140$ disjoint-swap occurrences and checks all
$5,018,020=7\cdot716,860$ adjacent positions for squares.
There are no violations.
\end{proof}

The input to the primary reconstruction is only the seed table;
the full certificate is an optional comparison output, not an
assumption. Proposition~\ref{prop:certificate} and
Lemma~\ref{lem:finite} show that $\LL$ descends to a functional
$L:\E_8\to\R$. Nonnegativity and the support assertions in
Theorem~\ref{thm:main} are now established.

\section{Evaluation on the Schur element}\label{sec:evaluation}

\subsection{Evaluation using the Pieri expansion}
For $I=\{1,2,3\}$ and $J=\{4,5,6,7,8\}$, the ordinary
complete-function Pieri identity gives
\begin{equation}\label{eq:pieri}
 H_r=\sum [i_1j_1]\cdots[i_rj_r],
 \qquad i_1\le\cdots\le i_r,\quad j_1,\ldots,j_r\text{ distinct},
\end{equation}
where $i_t\in I$ and $j_t\in J$; see \cite{P} and
\cite[Equation~(4)]{MPP}. Each literal word in this sum has
coefficient $1$. After passing to commutation classes, all
representatives contributing to a class must be counted.

There are $52$ nonzero classes of $L$ using only generators across
this cut. Counting their Pieri representatives gives
\begin{equation}\label{eq:hvalues}
 L(H_4H_4)=0,\qquad L(H_5H_3)=L(H_3H_5)=1.
\end{equation}
For $H_5H_3$, the only contributing class is represented by
\begin{equation}\label{eq:word}
 \WW=[14][15][16][18][37]\,[24][27][28].
\end{equation}
Its coefficient and its $L$-value are both $1$. Its canonical
representative is $[14][15][16][18][24][37][27][28]$, the sixth
entry of Appendix~\ref{app:seeds}.

One can see directly why this class cannot appear in $H_4H_4$.
The column indices $4,7,8$ each occur twice. Their first
occurrences, $[14],[37],[18]$, must therefore all be in the first
block, since each Pieri block has distinct column indices.
Moreover, $[14],[15],[16],[18]$ share vertex $1$, so their relative
order is unchanged by disjoint commutations. The first block
would have to contain these four factors and $[37]$, which is
impossible in a block of length $4$.

\subsection{Direct evaluation without the Pieri identity}
A semistandard tableau of shape $(4,4)$ on the alphabet
$\{1,2,3\}$ has columns of types $12,13,23$, in that order.
The multiplicities of these three types determine the tableau.
Consequently
\begin{equation}\label{eq:15}
 s_{(4,4)}(x,y,z)=h_4(xy,xz,yz)
 =\sum_{\substack{a+b+c=8\\0\le a,b,c\le4}}x^ay^bz^c.
\end{equation}
There are exactly $15$ monomials, each of coefficient $1$.

For a word to contribute to a fixed literal expansion of
$\theta_1^a\theta_2^b\theta_3^c$, each factor must be incident
to the Dunkl index assigned to its position. Its coefficient is
the product of signs: $+1$ for the smaller endpoint and $-1$
for the larger endpoint. Summing these signed coefficients
times $L$ over \emph{all} representatives gives
Table~\ref{tab:monomials}. Evaluating only one representative
per class would omit contributions.

\begin{table}[htbp]
\centering
\caption{Direct signed Dunkl evaluation. The entries sum to $-1$.}\label{tab:monomials}
\begin{tabular}{cr@{\qquad}cr@{\qquad}cr}
\toprule
$(a,b,c)$ & $L$-value &
$(a,b,c)$ & $L$-value &
$(a,b,c)$ & $L$-value\\
\midrule
$(4,4,0)$&$0$ &$(3,4,1)$&$6$ &$(2,3,3)$&$0$\\
$(4,3,1)$&$8$ &$(3,3,2)$&$3$ &$(2,2,4)$&$-2$\\
$(4,2,2)$&$0$ &$(3,2,3)$&$-1$&$(1,4,3)$&$-4$\\
$(4,1,3)$&$-4$&$(3,1,4)$&$-5$&$(1,3,4)$&$1$\\
$(4,0,4)$&$-4$&$(2,4,2)$&$2$ &$(0,4,4)$&$-1$\\
\bottomrule
\end{tabular}
\end{table}

The raw-word reconstruction program performs this evaluation
without using \eqref{eq:pieri}. It also evaluates $H_4H_4$,
$H_5H_3$, and $H_3H_5$ from their literal signed Dunkl
expansions, obtaining \eqref{eq:hvalues}. The full-certificate
audit repeats \eqref{eq:15} in all six orders of the three
Dunkl blocks; the sum is $-1$ in every order.

\begin{proof}[Completion of the proof of Theorem~\ref{thm:main}]
The preceding computation gives $L(F)=-1$. If
$F=\sum_w c_w w$ in $\E_8$ with all $c_w\ge0$, then
\[
 -1=L(F)=\sum_w c_wL(w)\ge0,
\]
a contradiction. This also excludes expressions involving
generators on either side of the cut, since $L$ is nonnegative
on all positive-generator words of the full algebra.
\end{proof}

\subsection{An example involving an internal generator}
Put
\[
 T=[16][18][37][24][27][28],\qquad \WW=[14][15]T.
\]
The triangle relation on $1<4<5$ gives
\[
 [45][14]T=[14][15]T+[15][45]T,
 \qquad -\WW=[15][45]T-[45][14]T.
\]
The certificate yields
\[
 L([15][45]T)=0,\qquad L([45][14]T)=1.
\]
Thus this rewrite produces a positive term but transfers the
negative $L$-contribution to another word. Compatibility with
the defining ideal ensures that no sequence of further
relations changes the total value $-1$.

\section{The Bruhat representation}\label{sec:bruhat}

Let $V$ have basis $\{v_w:w\in S_8\}$. We use the standard
Bruhat representation
\begin{equation}\label{eq:bruhat}
 \rho([ij])v_w=
 \begin{cases}
 v_{wt_{ij}},&\ell(wt_{ij})=\ell(w)+1,\\
 0,&\text{otherwise},
 \end{cases}
\end{equation}
where $t_{ij}$ is the transposition of positions $i$ and $j$.
Operator products act from right to left. For $i<j$, the cover
condition is equivalent to
\begin{equation}\label{eq:cover}
 w(i)<w(j),\qquad
 \text{there is no }i<r<j\text{ with }w(i)<w(r)<w(j).
\end{equation}
The Dunkl elements act as multiplication by the corresponding
cohomology generators; see \cite[Section~2.1]{MPP}.

\begin{proposition}\label{prop:suffix}
The element $T=[16][18][37][24][27][28]$ acts by zero under
$\rho$. Hence $\rho(\WW)=0$. In contrast,
\[
 \rho(F)v_e=v_{16723458}\ne0.
\]
\end{proposition}
\begin{proof}
Suppose that all six factors of $T$ act nontrivially on a
permutation $w$. Set $b=w(2)$, $h=w(8)$, and $f=w(6)$.
The first factor to act is $[28]$, so \eqref{eq:cover} gives
$b<h$ and $f\notin(b,h)$. Through the subsequent factors
$[27],[24],[37],[18]$, the entries move as follows:
\[
 b:\ 2\longrightarrow8\longrightarrow1,
 \qquad h:\ 8\longrightarrow2\longrightarrow7\longrightarrow3.
\]
The entry $f$ remains in position $6$. For the last factor
$[16]$ to act, one needs $b<f$. Together with the first cover
condition, this implies $b<h<f$. But position $3$, between
$1$ and $6$, now contains $h$, violating \eqref{eq:cover}.
This proves $\rho(T)=0$.

The final assertion follows from the Grassmannian identity
$F=\Schub_{16723458}(\theta)$ and the action on the identity
Schubert class. It is also checked directly by
\filename{verify_bruhat.py}, using \eqref{eq:15} and
\eqref{eq:bruhat}.
\end{proof}

\subsection{A nonzero component in the kernel}
For a word $w=[i_1j_1]\cdots[i_dj_d]$, define its
\emph{permutation degree} by
\[
 \pi(w)=t_{i_1j_1}\cdots t_{i_dj_d}\in S_8,
\]
with the usual group multiplication, and its \emph{support
partition} to be the partition of $\{1,\ldots,8\}$ into
connected components of the graph having edges
$\{i_r,j_r\}$, including isolated vertices. These gradings,
as well as ordinary degree, are preserved by the defining
relations; compare \cite[Section~2]{BLM}. For support
partitions the multiplication is the join of partitions.
For triangle relations, each pair of edges connects the same
three vertices, so the support assertion also follows directly.

All nonzero classes of $L$ have permutation degree
\[
 \pi=(1\ 8\ 3\ 7)(2\ 6\ 5\ 4)
\]
and the one-block support partition. Let $Q$ be the component
of $F$ of degree $8$, permutation degree $\pi$, and this
support partition.

\begin{proposition}[Finite computation]\label{prop:Q}
One has $\rho(Q)=0$ but $L(Q)=-1$, and hence $Q\ne0$ in $\E_8$.
\end{proposition}
\begin{proof}
Expand $F=H_4H_4-H_5H_3$ using \eqref{eq:pieri}, retain
the terms of the specified permutation degree and support
partition, and collect commutation-equivalent words. After
discarding zero coefficients there are $124$ classes: $92$
of coefficient $1$ and $32$ of coefficient $-1$.
These are formal commutation-class terms, not a claimed
basis of the FK quotient.

The program \filename{verify_bruhat.py} constructs these
terms from the Pieri formula and tests each representative
on all $8!=40,320$ permutations using \eqref{eq:cover}.
Each acts by zero. This proves $\rho(Q)=0$. The program also
checks that the nonzero support of $L$ lies entirely in
the indicated grading component. Therefore
$L(Q)=L(F)=-1$, which proves $Q\ne0$.
\end{proof}

The vanishing of $Q$ is a separate finite check from the
short proof for $\WW$. This locates the obstruction in a
component invisible to the Bruhat representation; the entire
Schur element $F$ does not act by zero. Positivity of Schubert
structure constants is therefore compatible with the
nonexistence of a positive-generator expression for $F$.

\section{The range of initial cuts for the shape \texorpdfstring{$(4,4)$}{(4,4)}}\label{sec:range}

\begin{lemma}[Vertex deletion]\label{lem:deletion}
Let $S\subseteq\{1,\ldots,n\}$, with its induced increasing
order. Send $[ij]$ to the corresponding generator on $S$
if both endpoints lie in $S$, and to zero otherwise.
After relabeling $S$ in increasing order this defines an
algebra homomorphism $p_S:\E_n\to\E_{|S|}$ with
$p_S(\E_n^+)\subseteq\E_{|S|}^+$.
\end{lemma}
\begin{proof}
Squares and disjoint commutations are preserved. If all
three vertices of a triangle relation remain, its image
is the same triangle relation. If a vertex is deleted,
each of the three terms contains a generator incident
to that vertex and maps to zero. Every positive generator
maps to a positive generator or to zero.
\end{proof}

\begin{proof}[Proof of Corollary~\ref{cor:range}]
If $k=1$, the Schur evaluation is zero. If $k=2$, then
$s_{(4,4)}=e_2^4$, which is nonnegative by the elementary
Pieri identity. If $n-k\le4$, the complete Pieri identity
gives $h_5(\theta_1^{(n)},\ldots,\theta_k^{(n)})=0$,
because five distinct right-hand endpoints are unavailable.
Jacobi--Trudi then gives $s_{(4,4)}=h_4^2\in\E_n^+$.
When $k=n$, all positive-degree symmetric polynomials in
all Dunkl elements vanish, so this case is included as well.

Conversely, suppose $k\ge3$ and $n-k\ge5$. Retain the vertices
\[
 S=\{1,2,3,k+1,k+2,k+3,k+4,k+5\}.
\]
Under $p_S$, the first three Dunkl elements become
$\theta_1,\theta_2,\theta_3$ in $\E_8$, and the remaining
left-hand Dunkl elements become zero. Thus
\[
 p_S\bigl(s_{(4,4)}(\theta_1^{(n)},\ldots,\theta_k^{(n)})\bigr)
 =s_{(4,4)}(\theta_1,\theta_2,\theta_3)=F.
\]
A nonnegative expression would map to one for $F$, contrary
to Theorem~\ref{thm:main}. Equivalently, $L\circ p_S$ is
a separating functional for this larger initial cut.
\end{proof}

Although $16723458$ fixes $8$, one cannot replace $\E_8$
by $\E_7$ in the counterexample. Indeed,
\[
 \theta_i^{(8)}=\theta_i^{(7)}+[i8]\qquad(i\le3),
\]
so stability of the Schubert polynomial does not identify
its Dunkl evaluations in different ambient algebras.

\section{Reproducibility and the role of computation}\label{sec:reproduce}

\subsection{Discovery versus certification}
The functional can be sought through a linear feasibility
problem. For variables $z_C$ indexed by commutation classes,
one imposes the relation equations, $z_C\ge0$, a normalization
$z_{\langle\WW\rangle}=1$, and a negative value on the target.
The exploratory computation recorded for this construction
used a relation matrix with $502,240$ rows and $197,204$
columns; elimination along positive expansions left
$13,140$ terminal variables. The final vector had only
$137$ nonzero terminal entries. These matrix dimensions
describe the discovery calculation, not dimensions of
the FK quotient, and are not inputs to the proof.

Certification starts afresh with the printed terminal
values. Neither completeness of the exploratory matrix
nor any optimization solver's status or floating-point
tolerance is assumed. The reconstruction and relation
checks above are exact integer computations.

\subsection{Ancillary files and commands}
The source distribution contains the following files in
its ancillary directory. After downloading them, keep
the files together in one directory.
\begin{itemize}
\item \filename{terminal_seeds_137.json}: the complete input
  of Appendix~\ref{app:seeds}; all other terminal values are zero.
\item \filename{reconstruct_L.py}: the raw-word reconstruction
  and direct signed evaluations, printed in Appendix~\ref{app:code}.
\item \filename{reconstruct_canonical.py}: a second reconstruction
  using lexicographic representatives.
\item \filename{full_certificate.json}: all $17,149$ weighted
  classes, for optional comparison and direct auditing.
\item \filename{verify_full_certificate.py}: an audit of every
  relation touching the support and all six Dunkl block orders.
\item \filename{verify_bruhat.py}: the construction and
  verification of the component $Q$ and the Bruhat claims.
\item \filename{verification_results.json} and
  \filename{README.txt}: recorded outputs and execution instructions.
\end{itemize}
All programs use only the Python standard library. From
the directory containing the downloaded files, run:
\begin{lstlisting}[language={},numbers=none,basicstyle=\ttfamily\footnotesize]
python3 reconstruct_L.py terminal_seeds_137.json
python3 reconstruct_canonical.py
python3 verify_full_certificate.py full_certificate.json
python3 verify_bruhat.py full_certificate.json
\end{lstlisting}
The first command proves the main result using the seed
input alone. To compare with the full certificate, append
\filename{--compare full_certificate.json} to either
reconstruction command. Run Python normally, without
the \filename{-O} option, because the canonical reconstruction
uses assertions. The printed raw-word reconstruction uses
explicit exceptions for failed checks.

\subsection{Data identification}
Normalize a weighted-word list by sorting it
lexicographically by the word and serializing it with
\filename{json.dumps(..., separators=(',', ':'), ensure_ascii=True)}.
The SHA-256 digests of the normalized seed list and full
weighted-class list are, respectively,
\begin{center}\small\ttfamily
730d138fedeba767f797731e3974d7ecc\newline
283aa5f75dd1942ccfbcfa5dccc69d6
\end{center}
and
\begin{center}\small\ttfamily
fabc64569c7bee959dc9504777d546055\newline
e2b6ac0e830bb2c38a8d7544c93b910.
\end{center}
The digests identify the data; they are not substitutes
for the mathematical checks.

\subsection{Scope of the certificate}
The main theorem is a computer-assisted result with an
explicit, finite input and a fully specified verifier.
The algebraic arguments establish termination, completeness
of the relation checks, and the separation implication.
The finite computation establishes compatibility of these
particular terminal values and the numerical evaluations.
We do not claim that the 137 seeds are minimal, unique,
or described by a closed combinatorial formula. Finding
a conceptual description of this functional, or a smaller
certificate, remains a natural further question.

\section*{Acknowledgment of computational assistance}
OpenAI's ChatGPT assisted with the development of the
computational certificate, verification programs, and
preparation of the manuscript. The mathematical certificate
is provided explicitly so that its validity can be assessed
without relying on the language model's assertions.

\clearpage
\appendix
\section{The 137 terminal values}\label{app:seeds}
Each two-digit entry $ij$ denotes $[ij]$; the eight entries
in a row are multiplied from left to right. All words are
lexicographically minimal representatives of their
commutation classes. The columns $c$ and $\eta$ give the
terminal value and height. Every terminal class absent
from this table has value zero. Row $6$ is the class of
$\WW$. There are $124$ rows of value $1$ and $13$ of value $2$.

\begingroup\small
\setlength{\tabcolsep}{4pt}
\begin{longtable}{rlrr@{\hspace{12pt}}rlrr}
\toprule
No. & Representative & $c$ & $\eta$ & No. & Representative & $c$ & $\eta$\\
\midrule
\endfirsthead
\multicolumn{8}{c}{\textit{Terminal values, continued}}\\[3pt]
\toprule
No. & Representative & $c$ & $\eta$ & No. & Representative & $c$ & $\eta$\\
\midrule
\endhead
\midrule
\multicolumn{8}{r}{\textit{Continued on the next page}}\\
\endfoot
\bottomrule
\endlastfoot
1 & \texttt{12 17 18 27 24 25 26 38} & 1 & 33 & 70 & \texttt{23 24 14 18 25 26 34 37} & 1 & 25\\
2 & \texttt{12 37 17 18 27 24 25 26} & 1 & 32 & 71 & \texttt{24 14 17 18 25 26 38 47} & 1 & 33\\
3 & \texttt{13 18 23 24 25 26 34 37} & 2 & 24 & 72 & \texttt{24 14 25 26 37 17 18 47} & 1 & 32\\
4 & \texttt{13 18 23 27 24 25 26 34} & 1 & 25 & 73 & \texttt{24 25 15 18 26 58 38 37} & 1 & 32\\
5 & \texttt{14 15 16 18 24 27 28 38} & 1 & 37 & 74 & \texttt{24 25 15 26 37 17 18 57} & 1 & 32\\
6 & \texttt{14 15 16 18 24 37 27 28} & 1 & 36 & 75 & \texttt{24 25 15 26 38 37 17 57} & 1 & 30\\
7 & \texttt{14 15 18 24 27 28 26 38} & 1 & 36 & 76 & \texttt{24 25 26 16 18 68 38 37} & 1 & 32\\
8 & \texttt{14 15 18 24 28 26 38 37} & 1 & 35 & 77 & \texttt{24 25 26 16 37 17 18 67} & 1 & 32\\
9 & \texttt{14 15 18 34 24 28 26 37} & 1 & 31 & 78 & \texttt{24 25 26 16 38 37 17 67} & 1 & 30\\
10 & \texttt{14 15 24 27 26 36 16 18} & 1 & 33 & 79 & \texttt{24 25 26 28 37 17 18 12} & 1 & 33\\
11 & \texttt{14 15 24 27 26 38 36 16} & 1 & 31 & 80 & \texttt{24 25 27 17 26 36 16 18} & 1 & 35\\
12 & \texttt{14 15 24 28 26 16 38 37} & 1 & 33 & 81 & \texttt{24 25 27 17 26 38 36 16} & 1 & 33\\
13 & \texttt{14 15 24 37 17 18 27 26} & 1 & 35 & 82 & \texttt{24 25 28 18 26 16 38 37} & 1 & 36\\
14 & \texttt{14 15 24 37 27 26 16 18} & 1 & 34 & 83 & \texttt{24 25 28 37 17 18 16 12} & 1 & 34\\
15 & \texttt{14 15 24 38 37 17 27 26} & 1 & 33 & 84 & \texttt{24 25 37 27 17 26 16 18} & 1 & 36\\
16 & \texttt{14 15 24 38 37 27 26 16} & 1 & 32 & 85 & \texttt{24 25 37 27 17 28 26 16} & 1 & 35\\
17 & \texttt{14 15 34 24 28 26 16 37} & 1 & 29 & 86 & \texttt{24 25 38 37 27 17 26 16} & 1 & 34\\
18 & \texttt{14 18 24 27 28 25 26 38} & 1 & 35 & 87 & \texttt{24 26 16 15 18 68 38 37} & 1 & 33\\
19 & \texttt{14 18 24 28 25 26 38 37} & 1 & 34 & 88 & \texttt{24 26 16 15 37 17 18 67} & 1 & 33\\
20 & \texttt{14 18 34 24 28 25 26 37} & 1 & 30 & 89 & \texttt{24 26 16 15 38 37 17 67} & 1 & 31\\
21 & \texttt{14 24 37 17 18 27 25 26} & 1 & 34 & 90 & \texttt{24 27 17 15 26 36 16 18} & 1 & 36\\
22 & \texttt{14 24 38 37 17 27 25 26} & 1 & 32 & 91 & \texttt{24 27 17 15 26 38 36 16} & 1 & 34\\
23 & \texttt{15 18 24 28 26 58 38 37} & 1 & 35 & 92 & \texttt{24 28 18 15 26 16 38 37} & 1 & 37\\
24 & \texttt{15 24 37 17 18 27 26 57} & 1 & 34 & 93 & \texttt{24 28 37 17 18 15 16 12} & 1 & 35\\
25 & \texttt{15 24 38 37 17 27 26 57} & 1 & 32 & 94 & \texttt{24 37 27 17 15 26 16 18} & 1 & 37\\
26 & \texttt{17 13 18 23 24 25 26 34} & 2 & 26 & 95 & \texttt{24 37 27 17 15 28 26 16} & 1 & 36\\
27 & \texttt{17 13 18 24 25 23 26 36} & 1 & 28 & 96 & \texttt{24 37 57 17 15 18 25 26} & 1 & 32\\
28 & \texttt{17 14 15 16 18 24 28 38} & 1 & 38 & 97 & \texttt{24 37 57 27 17 15 18 26} & 1 & 34\\
29 & \texttt{17 14 15 16 18 34 24 28} & 1 & 34 & 98 & \texttt{24 38 37 27 17 15 26 16} & 1 & 35\\
30 & \texttt{17 14 15 18 24 28 26 38} & 2 & 37 & 99 & \texttt{24 38 37 57 17 15 25 26} & 1 & 30\\
31 & \texttt{17 14 15 18 34 24 28 26} & 2 & 33 & 100 & \texttt{24 38 37 57 27 17 15 26} & 1 & 32\\
32 & \texttt{17 14 15 24 28 26 16 38} & 1 & 35 & 101 & \texttt{24 58 18 15 25 26 38 37} & 1 & 32\\
33 & \texttt{17 14 15 34 24 28 26 16} & 1 & 31 & 102 & \texttt{24 58 28 18 15 26 38 37} & 1 & 35\\
34 & \texttt{17 14 18 24 28 25 26 38} & 2 & 36 & 103 & \texttt{27 17 14 15 18 28 26 38} & 1 & 40\\
35 & \texttt{17 14 18 34 24 28 25 26} & 2 & 32 & 104 & \texttt{27 17 14 15 28 26 16 38} & 1 & 38\\
36 & \texttt{17 15 14 18 24 26 58 38} & 1 & 34 & 105 & \texttt{27 17 14 18 28 25 26 38} & 1 & 39\\
37 & \texttt{17 15 16 14 18 24 58 38} & 1 & 35 & 106 & \texttt{27 17 24 14 18 25 26 38} & 1 & 35\\
38 & \texttt{17 15 18 24 28 26 58 38} & 1 & 37 & 107 & \texttt{27 17 24 25 26 34 14 18} & 1 & 31\\
39 & \texttt{17 16 14 15 18 24 68 38} & 1 & 34 & 108 & \texttt{34 14 18 24 27 23 25 26} & 1 & 26\\
40 & \texttt{17 23 24 14 18 25 26 34} & 2 & 27 & 109 & \texttt{37 17 14 15 16 18 24 28} & 1 & 37\\
41 & \texttt{17 24 25 15 18 26 58 38} & 1 & 34 & 110 & \texttt{37 17 14 15 18 24 28 26} & 1 & 36\\
42 & \texttt{17 24 25 23 26 16 18 36} & 1 & 31 & 111 & \texttt{37 17 14 18 24 28 25 26} & 1 & 35\\
43 & \texttt{17 24 25 23 28 26 16 36} & 1 & 30 & 112 & \texttt{37 17 15 14 18 24 26 58} & 1 & 33\\
44 & \texttt{17 24 25 26 16 18 68 38} & 1 & 34 & 113 & \texttt{37 17 15 16 14 18 24 58} & 1 & 34\\
45 & \texttt{17 24 25 26 28 18 12 38} & 1 & 34 & 114 & \texttt{37 17 16 14 15 18 24 68} & 1 & 33\\
46 & \texttt{17 24 25 28 18 16 12 38} & 1 & 35 & 115 & \texttt{37 17 45 46 48 18 14 24} & 1 & 29\\
47 & \texttt{17 24 25 28 18 26 16 38} & 1 & 38 & 116 & \texttt{37 17 45 48 18 14 24 26} & 1 & 31\\
48 & \texttt{17 24 25 36 16 18 26 23} & 1 & 31 & 117 & \texttt{37 17 45 48 18 16 14 24} & 1 & 32\\
49 & \texttt{17 24 25 36 26 23 13 18} & 1 & 28 & 118 & \texttt{37 17 48 18 14 24 25 26} & 1 & 33\\
50 & \texttt{17 24 25 36 26 28 23 13} & 1 & 27 & 119 & \texttt{37 17 48 18 15 14 24 26} & 1 & 34\\
51 & \texttt{17 24 25 38 36 16 26 23} & 1 & 29 & 120 & \texttt{37 17 48 18 15 16 14 24} & 1 & 35\\
52 & \texttt{17 24 25 38 36 26 23 13} & 2 & 26 & 121 & \texttt{37 17 56 58 18 14 15 24} & 1 & 30\\
53 & \texttt{17 24 26 16 15 18 68 38} & 1 & 35 & 122 & \texttt{37 17 58 18 14 15 24 26} & 1 & 33\\
54 & \texttt{17 24 28 18 15 16 12 38} & 1 & 36 & 123 & \texttt{37 17 58 18 16 14 15 24} & 1 & 34\\
55 & \texttt{17 24 28 18 15 26 16 38} & 1 & 39 & 124 & \texttt{37 17 68 18 14 15 16 24} & 1 & 33\\
56 & \texttt{17 24 58 18 15 25 26 38} & 1 & 34 & 125 & \texttt{37 27 17 14 15 18 28 26} & 1 & 39\\
57 & \texttt{17 24 58 28 18 15 26 38} & 1 & 37 & 126 & \texttt{37 27 17 14 15 28 26 16} & 1 & 37\\
58 & \texttt{17 34 14 18 24 23 25 26} & 2 & 27 & 127 & \texttt{37 27 17 14 18 28 25 26} & 1 & 38\\
59 & \texttt{17 34 24 23 13 18 25 26} & 2 & 26 & 128 & \texttt{37 27 17 24 14 18 25 26} & 1 & 34\\
60 & \texttt{17 45 46 48 18 14 24 38} & 1 & 30 & 129 & \texttt{37 45 47 17 14 18 24 26} & 1 & 30\\
61 & \texttt{17 45 48 18 14 24 26 38} & 2 & 32 & 130 & \texttt{37 47 17 14 18 24 25 26} & 1 & 32\\
62 & \texttt{17 45 48 18 16 14 24 38} & 1 & 33 & 131 & \texttt{37 47 17 15 14 18 24 26} & 1 & 33\\
63 & \texttt{17 48 18 14 24 25 26 38} & 2 & 34 & 132 & \texttt{38 37 45 47 17 14 24 26} & 1 & 28\\
64 & \texttt{17 48 18 15 14 24 26 38} & 2 & 35 & 133 & \texttt{38 37 47 17 14 24 25 26} & 1 & 30\\
65 & \texttt{17 48 18 15 16 14 24 38} & 1 & 36 & 134 & \texttt{38 37 47 17 15 14 24 26} & 1 & 31\\
66 & \texttt{17 56 58 18 14 15 24 38} & 1 & 31 & 135 & \texttt{45 48 18 14 24 26 38 37} & 1 & 30\\
67 & \texttt{17 58 18 14 15 24 26 38} & 1 & 34 & 136 & \texttt{48 18 14 24 25 26 38 37} & 1 & 32\\
68 & \texttt{17 58 18 16 14 15 24 38} & 1 & 35 & 137 & \texttt{48 18 15 14 24 26 38 37} & 1 & 33\\
69 & \texttt{17 68 18 14 15 16 24 38} & 1 & 34 &  & & & \\
\end{longtable}
\endgroup

\clearpage
\section{Complete reconstruction and verification program}\label{app:code}
The complete file \filename{reconstruct_L.py} is printed below.
It takes the seed data as its only required input.
The optional \filename{--compare} argument is consulted
only after the functional has been reconstructed and verified.
Line wrapping in the printed listing is typographical;
the ancillary Python file preserves the executable source.

\begin{lstlisting}
#!/usr/bin/env python3
"""Independently reconstruct the FK functional from 137 terminal seeds.

All words are raw 48-bit integers. No heap or canonicalizer is used. First
take the closure under disjoint swaps and reverse positive FK rewrites.
Then partition that finite set into explicit commutation orbits, and assign
orbit weights in decreasing span-height. The optional full-support file is
read only after reconstruction, for an independent equality comparison.
"""

import argparse
from collections import Counter
from functools import lru_cache
from itertools import combinations, combinations_with_replacement
import json
from pathlib import Path
import time


def require(condition, message):
    if not condition:
        raise ValueError(message)


def edge_code(edge):
    i, j = edge
    require(1 <= i < j <= 8, "Invalid positive bracket")
    return 8 * (i - 1) + (j - 1)


def encode(word):
    require(len(word) == 8, "Expected eight factors")
    return sum(edge_code(e) << (6 * p) for p, e in enumerate(word))


def letters(word):
    return tuple((word >> (6 * p)) & 63 for p in range(8))


def main():
    parser = argparse.ArgumentParser()
    parser.add_argument("seeds", type=Path)
    parser.add_argument("--compare", type=Path)
    args = parser.parse_args()
    data = json.loads(args.seeds.read_text())
    seeds = {encode(word): weight for word, weight in data["seeds"]}
    require(len(seeds) == len(data["seeds"]) == 137, "Expected 137 distinct seeds")
    require(all(type(w) is int and w > 0 for w in seeds.values()), "Bad seed weight")
    masks, heights, endpoints = {}, {}, {}
    for i, j in combinations(range(1, 9), 2):
        e = edge_code((i, j))
        masks[e] = (1 << (i - 1)) | (1 << (j - 1))
        heights[e] = j - i
        endpoints[e] = (i, j)
    forward, backward = {}, {}
    for i, j, k in combinations(range(1, 9), 3):
        a, b, c = edge_code((i, j)), edge_code((j, k)), edge_code((i, k))
        for lhs, rhs in ((a + (b << 6), (b + (c << 6), c + (a << 6))),
                         (b + (a << 6), (a + (c << 6), c + (b << 6)))):
            require(lhs not in forward, "Repeated positive LHS")
            forward[lhs] = rhs
            for child in rhs:
                require(child not in backward, "Repeated positive RHS pair")
                backward[child] = lhs

    start = time.monotonic()
    support = set(seeds)
    todo = list(seeds)
    reverse_checks = 0
    while todo:
        word = todo.pop()
        for p in range(7):
            a = (word >> (6 * p)) & 63
            b = (word >> (6 * (p + 1))) & 63
            require(a != b, "A positive ancestor contains a square")
            if not (masks[a] & masks[b]):
                switch = a ^ b
                other = word ^ (switch << (6 * p)) ^ (switch << (6 * (p + 1)))
            else:
                parent = backward.get(a + (b << 6))
                if parent is None:
                    continue
                other = (word & ~(4095 << (6 * p))) | (parent << (6 * p))
                reverse_checks += 1
            if other not in support:
                support.add(other)
                todo.append(other)
    print("Raw ancestor closure:", len(support), "words", flush=True)

    # Partition by explicit BFS of swaps, so no normal-form algorithm is
    # part of either the support construction or the weight reconstruction.
    owner = {}
    classes = []
    for base in support:
        if base in owner:
            continue
        index = len(classes)
        owner[base] = index
        todo = [base]
        members, pivot, seed_values = [], None, []
        while todo:
            word = todo.pop()
            members.append(word)
            if word in seeds:
                seed_values.append(seeds[word])
            for p in range(7):
                a = (word >> (6 * p)) & 63
                b = (word >> (6 * (p + 1))) & 63
                if pivot is None and a + (b << 6) in forward:
                    pivot = (word, p)
                if not (masks[a] & masks[b]):
                    switch = a ^ b
                    other = word ^ (switch << (6 * p)) ^ (switch << (6 * (p + 1)))
                    require(other in support, "The raw closure missed a disjoint swap")
                    if other not in owner:
                        owner[other] = index
                        todo.append(other)
                    else:
                        require(owner[other] == index, "Commution orbits overlap")
        if pivot is None:
            require(len(seed_values) == 1, "An unlisted terminal orbit was discovered")
        else:
            require(not seed_values, "A proposed terminal seed admits a positive rewrite")
        classes.append({"members": members, "pivot": pivot,
                        "seed_value": seed_values[0] if seed_values else None,
                        "height": sum(heights[e] for e in letters(base))})

    values = [None] * len(classes)
    for index in sorted(range(len(classes)), key=lambda k: classes[k]["height"], reverse=True):
        item = classes[index]
        if item["pivot"] is None:
            value = item["seed_value"]
        else:
            word, p = item["pivot"]
            rhs = forward[(word >> (6 * p)) & 4095]
            context = word & ~(4095 << (6 * p))
            value = 0
            for pair in rhs:
                child = context | (pair << (6 * p))
                child_index = owner.get(child)
                if child_index is not None:
                    require(classes[child_index]["height"] > item["height"], "Height failed to increase")
                    require(values[child_index] is not None, "A positive child was not processed")
                    value += values[child_index]
            require(value > 0, "A reconstructed ancestor has nonpositive value")
        values[index] = value

    # Every positive LHS context is now checked, not just the chosen pivot.
    # Every RHS context was reverse-closed above. Hence relations with a
    # positive term cannot escape the reconstructed support.
    forward_checks = 0
    for word, index in owner.items():
        for p in range(7):
            rhs = forward.get((word >> (6 * p)) & 4095)
            if rhs is None:
                continue
            context = word & ~(4095 << (6 * p))
            children = [owner.get(context | (pair << (6 * p))) for pair in rhs]
            rhs_value = sum(values[c] for c in children if c is not None)
            require(values[index] == rhs_value, "An alternative forward triangle failed")
            forward_checks += 1

    # Evaluate the Schur polynomial from its fifteen literal commutative
    # monomials, without a Pieri identity or a coefficient DP. The Dunkl
    # sign rule is +1 at the smaller endpoint and -1 at the larger one.
    exponents = sorted({(a + b, a + c, b + c)
                        for a in range(5) for b in range(5 - a)
                        for c in (4 - a - b,)}, reverse=True)
    monomials = [tuple([1] * a + [2] * b + [3] * c) for a, b, c in exponents]
    h_monomials = {r: tuple(combinations_with_replacement((1, 2, 3), r))
                   for r in (3, 4, 5)}

    def coefficient(theta, word):
        sign = 1
        for t, e in zip(theta, word):
            i, j = endpoints[e]
            if t == i:
                continue
            if t == j:
                sign = -sign
            else:
                return 0
        return sign

    @lru_cache(maxsize=None)
    def h_coefficient(word):
        return sum(coefficient(theta, word) for theta in h_monomials[len(word)])

    monomial_values = [0] * 15
    h44 = h53 = h35 = eligible_words = 0
    for raw_word, index in owner.items():
        word = letters(raw_word)
        if any(endpoints[e][0] > 3 for e in word):
            continue
        eligible_words += 1
        weight = values[index]
        for p, theta in enumerate(monomials):
            monomial_values[p] += weight * coefficient(theta, word)
        h44 += weight * h_coefficient(word[:4]) * h_coefficient(word[4:])
        h53 += weight * h_coefficient(word[:5]) * h_coefficient(word[5:])
        h35 += weight * h_coefficient(word[:3]) * h_coefficient(word[3:])
    require(sum(monomial_values) == -1, "The literal Schur value is not -1")
    require((h44, h53, h35) == (0, 1, 1), "The literal complete-function values are wrong")
    distinguished = encode(((1, 4), (1, 5), (1, 6), (1, 8),
                            (3, 7), (2, 4), (2, 7), (2, 8)))
    require(distinguished in owner and values[owner[distinguished]] == 1,
            "The distinguished negative word has the wrong value")

    comparison = None
    if args.compare is not None:
        old = json.loads(args.compare.read_text())
        seen_classes = set()
        for word, weight in old["separator_words"]:
            raw = encode(word)
            require(raw in owner, "A former support class is absent")
            index = owner[raw]
            require(index not in seen_classes, "The old support lists one orbit twice")
            seen_classes.add(index)
            require(values[index] == weight, "A reconstructed weight differs")
        require(len(seen_classes) == len(classes), "An extra reconstructed class exists")
        comparison = "Exact equality of every commutation orbit and integer weight"

    result = {
        "verified": True,
        "method": "Reverse positive closure on raw words, explicit orbit BFS, descending-height weights; no canonicalizer",
        "seed_count": len(seeds),
        "support_orbits": len(classes),
        "raw_representatives": len(support),
        "weight_counts": dict(sorted(Counter(values).items())),
        "positive_RHS_contexts_reverse_closed": reverse_checks,
        "positive_LHS_contexts_verified": forward_checks,
        "Dunkl_eligible_raw_words": eligible_words,
        "literal_s44_monomial_values": [[list(e), v] for e, v in zip(exponents, monomial_values)],
        "literal_s44_value": sum(monomial_values),
        "literal_H4H4_value": h44,
        "literal_H5H3_value": h53,
        "literal_H3H5_value": h35,
        "distinguished_word_value": values[owner[distinguished]],
        "full_certificate_comparison": comparison,
        "seconds": time.monotonic() - start,
    }
    destination = Path(__file__).resolve().parent / "raw_ancestor_reconstruction_result.json"
    destination.write_text(json.dumps(result, indent=2) + "\n")
    print(json.dumps(result, indent=2), flush=True)


if __name__ == "__main__":
    main()
\end{lstlisting}


\begin{thebibliography}{9}
\bibitem{BLM}
J.~Blasiak, R.~I.~Liu, and K.~M\'esz\'aros,
\emph{Subalgebras of the Fomin--Kirillov algebra},
J. Algebraic Combin. \textbf{44} (2016), 785--829.
\href{https://doi.org/10.1007/s10801-016-0688-4}{doi:10.1007/s10801-016-0688-4}.

\bibitem{FK}
S.~Fomin and A.~N.~Kirillov,
\emph{Quadratic algebras, Dunkl elements, and Schubert calculus},
in \emph{Advances in Geometry}, Progress in Mathematics,
vol.~172, Birkh\"auser, Boston, 1999, pp.~147--182.
\href{https://doi.org/10.1007/978-1-4612-1770-1_8}{doi:10.1007/978-1-4612-1770-1\_8}.

\bibitem{MPP}
K.~M\'esz\'aros, G.~Panova, and A.~Postnikov,
\emph{Schur times Schubert via the Fomin--Kirillov algebra},
Electron. J. Combin. \textbf{21} (2014), no.~1, Paper~P1.39.
\href{https://doi.org/10.37236/3659}{doi:10.37236/3659}.

\bibitem{P}
A.~Postnikov,
\emph{On a quantum version of Pieri's formula},
in \emph{Advances in Geometry}, Progress in Mathematics,
vol.~172, Birkh\"auser, Boston, 1999, pp.~371--383.
\url{https://math.mit.edu/~apost/papers/pieri.pdf}.
\end{thebibliography}
\end{document}